\documentclass[11pt]{article}

\usepackage{latexsym}
\usepackage{bbm}
\usepackage{amsmath}
\usepackage{amsfonts}
\usepackage{amssymb}
\usepackage{multirow}
\usepackage{latexsym}
\usepackage[dvips]{graphicx}
\usepackage{overpic}
\usepackage{graphicx}
\usepackage{relsize}
\usepackage{leftidx}
\usepackage{setspace}
\usepackage{color}
\allowdisplaybreaks
\newtheorem{theorem}{\bf Theorem}[section]
\newtheorem{lemma}[theorem]{\bf Lemma}
\newtheorem{prop}[theorem]{\bf Proposition}

\def \bR {\Bbb R}

\def \and {\, \mb
ox{\rm and}\, }

\def \supp {\,{\rm supp}\,}

\def \max{\,{\rm max}}

\makeatletter
\def\R{\mathbb{R}^n}

\newcommand{\Rmnum}[1]{\expandafter\@slowromancap\romannumeral #1@}
\newcommand{\norm}[1]{\Vert#1\Vert}

\makeatother

\begin{document}
\title {\bf The Hilbert transform along the parabola fails to be of weak type (1,1)}

\author{Wei Hu \thanks{School of Mathematics and Statistics, HNP-LAMA, Central South University, Changsha, People's Republic of China. E-mail address:{\it hu\_wei@csu.edu.cn}.}, \quad Zuoshunhua Shi \thanks{School of Mathematics and Statistics, HNP-LAMA, Central South University, Changsha, People's Republic of China. E-mail address:
{\it shizsh@csu.edu.cn}.} \quad and \quad Yongliang Zhou \thanks{College of Mathematical Sciences, Harbin Engineering University, Harbin 150001, P. R. China. E-mail address: {\it  zhouyongliang@hrbeu.edu.cn}.} }

\date{}
\maketitle{}

\begin{abstract}
We present a construction of smooth nonnegative counterexamples to the weak $(1,1)$ estimate for the Hilbert transform along the parabola. More precisely, for each integer $J\geq1$, there exists a nonzero $f_J\in C_0^\infty((0,1)^2)$, a positive number $\theta_J$, and a bounded measurable set $V_J\subseteq\{(x,y):x>2,\ y>5\}$ such that $Hf_J>\theta_J$ on $V_J$ and
$\theta_J|V_J|/\norm{f_J}_1\geq J/2^{34}$. Our construction combines a deterministic pair estimate and an expected support estimate for one finite recursive permutation model. In a suitable sense, a weighted Radon transform $T$ is shown to be bounded above by the Hilbert transform along the parabola. Then we shall use the pair estimates and expected support estimates to prove that $T$ fails to be of weak type (1,1).
\end{abstract}

\section{Introduction}
\label{sec:introduction}
For a Schwartz function $f\in\mathcal{S}(\mathbb{R}^2)$, the Hilbert transform along the parabola is defined by
\begin{equation}\label{eq:H}
 Hf(x,y)=p.v.\int_{\mathbb{R}} f(x-t,y-t^2)\,\frac{dt}{t}
 =\lim_{\epsilon\rightarrow0}
       \int_{|t|>\epsilon}f(x-t,y-t^2)\,\frac{dt}{t}.
\end{equation}
For fixed $\epsilon>0$, the truncated integral is equal to the integral of $(f(x-t,y-t^2)-f(x+t,y-t^2))/t$ on $(\epsilon,\infty)$. This limit exists everywhere since $f(x-t,y-t^2)-f(x+t,y-t^2)=O(t)$ as $t\rightarrow 0$.

In this paper, we consider the question whether there is a finite constant $C$, independent of
$f$ and $\lambda$, such that
\begin{equation}\label{eq:weak-question}
 \bigl|\{(x,y)\in\bR^2:|Hf(x,y)|>\lambda\}\bigr|
 \leq \frac{C}{\lambda}\norm{f}_{L^1(\bR^2)}
 \qquad f\in\mathcal S(\bR^2),\ \lambda>0.
\end{equation}
Our main result is the following theorem. As a consequence, the Hilbert transform along the parabola fails to be of weak type (1,1).
\begin{theorem}\label{thm:main}
For every integer $J\geq1$, there exist a nonzero nonnegative function
$f_J\in C_0^\infty((0,1)^2)$, a number
$\theta_J>0$, and a bounded measurable set
$V_J\subseteq\{(x,y):x>2,\ y>5\}$ such that
\begin{equation}\label{eq:main-witness}
 Hf_J(x,y)>\theta_J\quad on\quad V_J,
 \qquad
 \frac{\theta_J|V_J|}{\|{f_J}\|_{L^1(\bR^2)}}
       \geq\frac{J}{2^{34}}.
\end{equation}
Moreover, the integral for $Hf_J$ is absolutely
convergent and its negative-variable branch is identically zero on $V_J$.
\end{theorem}

The mapping properties of the Hilbert transform along the parabola
have attracted considerable attention in harmonic analysis. The \(L^p\) boundedness of \(H\) for \(1<p<\infty\) was established in the 1970s through the pioneering work of Nagel, Rivière and Wainger \cite{NRW1976}; see the classical survey of Stein and Wainger \cite{SW1978} for the earlier motivation and treatment. Originating in $L^p$ estimates for parabolic partial differential equations in Fabes \cite{Fabes1966}, it gradually evolved into a general theory of singular Radon transforms, bringing together oscillatory integral estimates, Littlewood-Paley theory, nilpotent Lie groups, and differential geometry; see Christ \cite{Christ1985Nilpotent}, M{\"u}ller \cite{Muller1983}, Duoandikoetxea and Rubio \cite{DuoandikoetxeaRubio1986}, Christ, Nagel, Stein, and Wainger \cite{CNSW1999}, and Stein \cite{Stein1993}.

However, the endpoint case \(p=1\) remains considerably more delicate. In 1987, Christ and Stein \cite{ChristStein1987} established a local weak-type \(L\log L\) estimate for a general class of singular integral operators. Subsequently, Christ \cite{Christ1988} proved that \(H\) maps the parabolic Hardy space \(H^1_{\mathrm{par}}(\mathbb R^2)\) into \(L^{1,\infty}(\mathbb R^2)\). Grafakos \cite{Grafakos1991} extended this result to an analytic family of singular integral operators associated with the parabola, and
showed a family of parabolic dilation invariant operators fails to be of weak type $(1,1)$ . A further refinement was obtained by Seeger and Tao \cite{SeegerTao2001}, who established the sharp Lorentz space estimate from the product Hardy space \(H^1_{\mathrm{prod}}(\mathbb R^2)\) into \(L^{1,2}(\mathbb R^2)\).

In this direction, a major advance was made by Seeger, Tao and Wright \cite{STW}. They introduced a geometric stopping-time argument and established the weak-type \(L\log\log L\) estimate
\[
\big|\{x\in\mathbb R^2:|H f(x)|>\lambda\}\big|
\leq C
\int_{\mathbb R^2}\frac{|f(x)|}{\lambda}
\log\log\left(e^2+\frac{|f(x)|}{\lambda}\right)\,dx
\]
for every \(\lambda>0\). More recently, Cladek and Ou \cite{CladekOu2018} established sharp sparse bounds for Hilbert transforms along monomial curves, yielding weighted norm inequalities. In a closely related direction, Cladek and Krause \cite{CladekKrause2024} improved the endpoint estimates of Seeger, Tao and Wright for the lacunary spherical maximal operator. Despite these developments, to the best of our knowledge, the above weak-type \(L\log\log L\) estimate remains the strongest known endpoint estimate for the Hilbert transform along the parabola. Whether \(H\) is of weak type \((1,1)\) remains a longstanding open problem. The answer is given by Theorem \ref{thm:main}.

Our proof of the main result is based on the argument in A. Chang, P. Shmerkin, and V. Suomala \cite{CSS}. More precisely, the random-grid construction and the first-good-hit method used for the support estimate are adapted from \cite{CSS}. We give the needed specialization in full, including the word count, the lower-tail estimate and the conditional-independence argument.

The proof consists of three parts. First, we relate $H$ to the weighted Radon transform
\begin{equation}\label{eq:T-intro}
 TF(s,z)=\frac1s\int_{\bR}F(u,z+su)\,du,
 \qquad s>0.
\end{equation}
We will show that $T$ is weaker than $H$ in a suitable sense. Hence it suffices to prove that $T$ is not of weak type (1,1).
Second, a finite recursive permutation family supplies both a pair bound valid for every realization and a support bound in expectation. Third, a common pair of thresholds captures mass across all the chosen bands for a single realization. Swapping the coordinates gives the identity, with the notation $\mathrm{swap}(u,v)=(v,u)$,
\begin{equation}\label{eq:roadmap-swap}
 T(F\circ\mathrm{swap})(1/t,-x/t)=t^3TF(t,x),
 \qquad ds\,dz=t^{-3}\,dt\,dx.
\end{equation}
This converts the captured mass into a weak type ratio. The last step transfers the same mollified function to~\eqref{eq:H}.

Now we give some notations in this paper. The symbols $|E|$ and $\norm{f}_1$ refer to Lebesgue measure and the
Lebesgue $L^1$ norm in the relevant Euclidean space. Euclidean length on a
line is denoted explicitly by $\operatorname{length}$. We use
$a_+=\max(a,0)$. Half-open grid squares are used to make addresses unique. For a set $A$, its characteristic function is denoted by $\mathbf{1}_A$. If $A$ is a finite set, $\sharp A$ denotes the number of elements in $A$.

\section{Two integral operators}
\label{sec:transfer}
In this section, we shall introduce a truncated parabolic Hilbert transform and a weighted Radon transform. Both operators are related to $H$ in (\ref{eq:H}) for large output variables $x$ and $y$.

For nonnegative $g\in C_0^\infty(\bR\times(0,1))$, extended by zero,
define its positive parabolic far field by
\begin{equation}\label{tr:P}
 Pg(x,y)=\mathbf{1}_{\{y>5\}}(x,y)\int_0^1
       \frac{g(x-\sqrt{y-v},v)}{2(y-v)}\,dv.
\end{equation}
For each $F\in C_0^\infty(\bR^2)$, consider a weighted Radon transform by
\begin{equation}\label{tr:T}
 TF(s,z)=s^{-1}\int_\bR F(u,z+su)\,du,\qquad s>0.
\end{equation}
In fact, this also defines $TF$ almost everywhere for an integrable $F$. The Fubini theorem gives
\begin{equation}\label{tr:section-L1}
 \int_\bR |TF(s,z)|\,dz\leq s^{-1}\norm{F}_1.
\end{equation}
All measures in this section are two-dimensional Lebesgue measures.
Let $C_P,C_T\in[0,\infty]$ be the best weak $(1,1)$ constants on the nonzero nonnegative smooth compactly supported functions just specified:
\begin{align}
 C_P&=\sup_{g,\lambda>0}
       \frac{\lambda|\{Pg>\lambda\}|}{\norm g_1},\label{tr:CP}\\
 C_T&=\sup_{F,\lambda>0}
       \frac{\lambda|\{(s,z):s>0,\ TF(s,z)>\lambda\}|}{\norm F_1}.
       \label{tr:CT}
\end{align}
Here and below $\norm g_1$ means $\norm{g}_{L^1}$.

\begin{prop}\label{tr:constants}
The extended constants satisfy
\begin{equation}\label{tr:comparability}
 C_T\leq C_P\leq6C_T.
\end{equation}
If~\eqref{eq:weak-question} holds with constant $C_H$, then
$C_P\leq3C_H$. If $C_P=\infty$, there exist a sequence of nonnegative $g_j\in C_0^\infty(\bR\times(0,1))$, each supported horizontally in an interval of length two, and a sequence of numbers $\lambda_j>0$, such that the weak type ratio $\lambda_j|\{(x,y):Hg_j=Pg_j>\lambda_j\}|/\|g_j\|_1$ tends to infinity.
\end{prop}

We prove a more explicit window statement as part of the argument.

\begin{lemma}\label{tr:window}
Let $F\in C_0^\infty(\bR^2)$ be nonnegative and nonzero, let $\lambda>0$,
and let $K\subset(0,\infty)\times\bR$ be compact. Put
$E=K\cap\{TF>\lambda\}$. There exist a nonnegative
$g\in C_0^\infty((0,1)^2)$ with $\norm g_1=\norm F_1$, a number
$\theta>0$, and a bounded measurable set $V\subseteq\{x>2,y>5\}$ such that
\begin{equation}\label{tr:window-ratio}
 Hg=Pg>\theta\ \hbox{on }V,
 \qquad \theta|V|=\lambda|E|.
\end{equation}
The negative-variable branch of $Hg$ vanishes on $V$, and its defining integral is absolutely convergent there.
\end{lemma}

\subsection{The horizontal localization}
For $y>5$, substitute $v=y-t^2$ in the positive branch. Every nonzero
term has $t=\sqrt{y-v}>\sqrt{y-1}>2$, and $dv=-2t\,dt$. Thus
\begin{align}
 Pg(x,y)&=\int_{t>2}g(x-t,y-t^2)\,\frac{dt}{t}\notag\\
 &=\int_{u<x-2}\frac{g(u,y-(x-u)^2)}{x-u}\,du.
 \label{tr:branch}
\end{align}
No principal value is involved in these equations.

Choose a cut-off $\eta\in C_0^\infty((-1,1))$, nonnegative and strictly positive
on $[-3/4,3/4]$, and put
\[
 D(u)=\sum_{j\in\mathbb Z}\eta(u-j),\qquad
 \psi_j(u)=\eta(u-j)/D(u).
\]
The denominator is positive, the sum is locally finite, and the smooth
functions $\psi_j$ form a partition of unity with support in $(j-1,j+1)$.
For a given $g$, let $g_j(u,v)=\psi_j(u)g(u,v)$. Only finitely many
$g_j$ are nonzero, and
\begin{equation}\label{tr:mass-partition}
 \sum_j\norm{g_j}_1=\norm g_1.
\end{equation}
For each $(x,y)$ with $y>5$, the possible horizontal coordinates belong to
\[
 I_{x,y}=[x-\sqrt y,x-\sqrt{y-1}],\qquad
 |I_{x,y}|=\frac1{\sqrt y+\sqrt{y-1}}<\frac14.
\]
If $Pg_j(x,y)>0$, then $j$ lies in
$(\inf I_{x,y}-1,\sup I_{x,y}+1)$. This interval has length less than
$9/4$ and contains at most three integers. Consequently
\begin{equation}\label{tr:three-overlap}
 \{Pg>\lambda\}\subseteq\bigcup_j\{Pg_j>\lambda/3\}.
\end{equation}
Let $C_{\mathrm{loc}}$ be defined as in~\eqref{tr:CP}, where the supremum is taken over all nonnegative $g\in C_0^{\infty}(\bR\times(0,1))$ whose horizontal support lies in an interval of length two.
Equations~\eqref{tr:mass-partition}--\eqref{tr:three-overlap} give
\begin{equation}\label{tr:localization}
 C_{\mathrm{loc}}\leq C_P\leq3C_{\mathrm{loc}}.
\end{equation}
For the second inequality it suffices to consider finite
$C_{\mathrm{loc}}$, apply its defining bound at threshold $\lambda/3$ and sum. For infinite $C_{\mathrm{loc}}$ the inequality is obvious. Horizontal translations preserve all the relevant norms, so the localized support interval can be taken to be $[0,2]$.

\subsection{The comparison between $P$ and $T$}
Suppose $g$ is supported in $[0,2]\times(0,1)$, and set
\begin{equation}\label{tr:shear}
 F(u,w)=g(u,w-u^2).
\end{equation}
This is nonnegative, smooth and compactly supported. The
Jacobian of this changes of variables is one, so
$\norm F_1=\norm g_1$.
If $Pg(x,y)>0$, then~\eqref{tr:branch} implies $x>2$. At any
$x>2,y>5$, a nonzero value of $F(u,y-x^2+2xu)$ has $u\in[0,2]$
and $y-(x-u)^2\in(0,1)$. Since $x-u>0$, it follows that $x-u>2$.
The restriction in~\eqref{tr:branch} is therefore automatic. With
\begin{equation}\label{tr:physical-change}
 s=2x,\qquad z=y-x^2,
\end{equation}
we obtain
\begin{equation}\label{tr:exact-shear}
 Pg(x,y)=\int_\bR\frac{F(u,z+su)}{x-u}\,du.
\end{equation}
On its integrand's support, $0\leq u\leq2$ and $x-u>2$, whence
$x^{-1}\leq(x-u)^{-1}\leq2x^{-1}$. Thus
\begin{equation}\label{tr:pointwise-comparison}
 2TF(s,z)\leq Pg(x,y)\leq4TF(s,z).
\end{equation}
The Jacobian of~\eqref{tr:physical-change} is two. If $C_T<\infty$,
\[
 \lambda|\{Pg>\lambda\}|
 \leq\frac\lambda2|\{s>0:TF(s,z)>\lambda/4\}|
 \leq2C_T\norm F_1.
\]
This gives $C_{\mathrm{loc}}\leq2C_T$ and hence $C_P\leq6C_T$.
The case $C_T=\infty$ requires no separate estimate.

\subsection{Finite-window embedding}
Fix nonzero $F\geq0$ in $C_0^\infty(\bR^2)$, and choose $U,W\geq1$
with $\supp F\subset[-U,U]\times[-W,W]$. Fix
$u_0=1/2$, $w_0=3/4$ and a number $b>0$ such that $bW<1/16$.
For $a>0$ satisfying $aU<1/16$, define
\begin{equation}\label{tr:compressed-source}
 F_a(u',w')
 =
 \frac1{ab}F\left(\frac{u'-u_0}{a},\frac{w'-w_0}{b}\right),
 \qquad g_a(u',v')=F_a(u',v'+(u')^2).
\end{equation}
Both changes of variables preserve the $L^1$ norm. On the support of $F_a$,
\[
 7/16<u'<9/16,\qquad 11/16<w'<13/16.
\]
In particular $0<w'-(u')^2<1$ with positive margins. Thus
$g_a\in C_c^\infty((0,1)^2)$ and
\begin{equation}\label{tr:compressed-mass}
 \norm{g_a}_1=\norm{F_a}_1=\norm F_1.
\end{equation}
For $s>0,z\in\R$, set
\begin{equation}\label{tr:affine-output}
 s'=\frac ba s,\qquad z'=bz+w_0-s'u_0.
\end{equation}
The substitution $u'=u_0+au$ gives
\begin{equation}\label{tr:covariance}
 TF_a(s',z')=\frac{a}{b^2}TF(s,z),
 \qquad \left|\frac{\partial(s',z')}{\partial(s,z)}\right|=\frac{b^2}{a}.
\end{equation}
Associate physical outputs
\begin{equation}\label{tr:embed-physical}
 x'=s'/2,\qquad y'=z'+(s')^2/4.
\end{equation}
On any compact $K\subset(0,\infty)\times\R$, $s$ has a positive
minimum and $z$ is bounded. As $a\downarrow0$, $s'$ tends uniformly
to infinity, and
\[
 y'=(s')^2/4-u_0s'+w_0+bz.
\]
Hence a single sufficiently small $a$ places the image of all of $K$
in $\{x'>2,y'>5\}$. The total output Jacobian in
\eqref{tr:affine-output}--\eqref{tr:embed-physical} is $b^2/(2a)$.
By~\eqref{tr:pointwise-comparison}, the image $V$ of
$E=K\cap\{TF>\lambda\}$ satisfies
\[
 Pg_a>\theta,\qquad \theta=2a\lambda/b^2,
 \qquad \theta|V|=\lambda|E|.
\]
Because $g_a$ is supported in the open unit square and $x'>2$, its
negative-parameter branch is zero there: for $t<0$, $x'-t>2$ cannot
be a horizontal source coordinate. Every nonzero positive term has
$t>\sqrt{y'-1}>2$, and $t$ is bounded for each output. Thus the integral
is absolutely convergent and $Hg_a=Pg_a$ on $V$. This proves
Lemma~\ref{tr:window}.

For the reverse comparison in Proposition~\ref{tr:constants}, suppose
$C_P<\infty$ and apply the same construction to
\[
 K_j=\{(s,z):1/j\leq s\leq j,\ |z|\leq j\}.
\]
The $P$ estimate,~\eqref{tr:compressed-mass}, and the cancellation of
threshold and Jacobian factors yield
\[
 \lambda|K_j\cap\{TF>\lambda\}|\leq C_P\norm F_1.
\]
The windows increase to $(0,\infty)\times\R$. The monotone convergence theorem implies $C_T\leq C_P$. If $C_P=\infty$ the comparison is automatic.

\subsection{The comparison between $P$ and $H$}
For completeness consider any $g$ supported horizontally in $[c,c+2]$
and vertically in $(0,1)$. At an output with $y>5$ and $Pg(x,y)>0$,
there are source coordinates $u,v$ such that
$x=u+\sqrt{y-v}>c+2$. A nonzero negative-parameter term would require
a source coordinate
\[
 u'=x+\sqrt{y-v'}>c+4,\qquad v'\in(0,1),
\]
contradicting $u'\leq c+2$. All nonzero terms have $|t|>2$, so
\begin{equation}\label{tr:signed-equality}
 Hg=Pg\quad\hbox{on }\{y>5:Pg>0\}.
\end{equation}
The definition of weak bound for $H$
implies $C_{\mathrm{loc}}\leq C_H$ and $C_P\leq3C_H$.

Finally, if $C_P=\infty$, choose for each $j\geq1$ an admissible $g$
and $\lambda>0$ satisfying
 $$\lambda|\{Pg>\lambda\}|>3j\norm g_1.$$
If every nonzero localized piece in~\eqref{tr:mass-partition} satisfied
\[
 (\lambda/3)|\{Pg_i>\lambda/3\}|\leq j\norm{g_i}_1,
\]
then~\eqref{tr:three-overlap} would contradict this choice. One piece
therefore has ratio greater than $j$ at threshold $\lambda/3$.
Equation~\eqref{tr:signed-equality} transfers that piece to $H$.
This completes Proposition~\ref{tr:constants}. With the comparisons, we still do not know whether these constants are finite.

\section{Recursive permutation sets and strip estimates}
\label{sec:random-family}
In this section, we shall use the random-grid construction and the first-good-hit method in \cite{CSS} to establish strip estimates for our purpose. Estimates in this section paly an important role in our proof of Theorem \ref{thm:main}.

Divide $[0,1)^2$ into sixteen equal half-open squares, in four columns and four rows. Choose a uniform permutation of the four rows. For our purpose, we retain the corresponding one square in each column. Repeat this procedure independently inside every retained square for $m$ generations. Write $S_m(\omega)$ for the resulting union of terminal squares, and put $N=4^m$. It is clear that every realization has precisely one terminal square in each of the $N$ global columns and rows. By induction, one can see that there is a permutation $P_{m,\omega}$ of $\{0,\ldots,N-1\}$ such that
\begin{equation}\label{rf:set}
 S_m(\omega)=\bigcup_{i=0}^{N-1}
 \left[\frac iN,\frac{i+1}N\right)
 \times\left[\frac{P_{m,\omega}(i)}N,
             \frac{P_{m,\omega}(i)+1}N\right).
\end{equation}
Define the actual unit-width strip multiplicity by
\begin{equation}\label{rf:multiplicity}
 n_{m,\omega}(t,x)=\sum_{i=0}^{N-1}
   \mathbf{1}_{\{|x-it-P_{m,\omega}(i)-1/2|<1/2\}},\qquad t>0,
\end{equation}
and let $W_R=[R,eR]\times\bR$ for $R>0$. Now we shall present the desired pair estimate and the support estimate in expectation for $n_{m,\omega}$.

\begin{theorem}\label{rf:estimates}
For every realization, every $m\geq1$ and every $R\geq2000$,
\begin{align}
 \int_{W_R}n_{m,\omega}\,\frac{dt\,dx}{t}&=N,\label{rf:mass}\\
 \int_{W_R}n_{m,\omega}(n_{m,\omega}-1)\,\frac{dt\,dx}{t}
      &\leq\frac{6Nm}{R^2}.\label{rf:pairs}
\end{align}
For every $R\geq2000$ and each integer $m\geq4eR$, the same law satisfies
\begin{equation}\label{rf:thin-support}
 \mathbb{E}\int_{W_R}\mathbf{1}_{\{n_{m,\omega}>0\}}\,\frac{dtdx}{t}
        \leq\frac{2^{21}NR^2}{m}.
\end{equation}
The first two conclusions hold for any deterministic recursive choices
of the parent permutations. The last inequality uses the stipulated random law.
\end{theorem}

We prove the support assertion through the following more detailed
projection estimate. The method is adapted from the grid construction and first-good-hit argument of Chang, Shmerkin, and Suomala \cite{CSS}; see for example Definitions 2.2-2.3, Lemmas 4.9, 4.15, 4.16, and Proposition 4.17 there. The required estimates, including their explicit word probabilities and exceptional sets, are proved below.

\begin{prop}\label{rf:projection}
Let $k\geq2$ and $m\geq4^k$ be integers, and let
$4\leq|s|\leq4^k$. For the orthogonal scalar projection
\[
 \pi_s(u,v)=\frac{v-su}{\sqrt{1+s^2}},
\]
one has
\begin{equation}\label{rf:projection-average}
 \mathbb{E}|\pi_s(S_m)|\leq\frac{2^{14}4^k}{m}.
\end{equation}
Moreover, there is a measurable exceptional set $E_{s,k,m}$ of scalar
intercepts such that
\begin{equation}\label{rf:exception-size}
 |E_{s,k,m}|\leq\sqrt2\exp\left(-\frac{m}{8192\cdot4^k}\right),
\end{equation}
and, for every $z\notin E_{s,k,m}$,
\begin{equation}\label{rf:hit-probability}
 \mathbb{P}\bigl[\pi_s^{-1}(z)\cap S_m\ne\varnothing\bigr]
       \leq\frac{2^{14}4^k}{m}.
\end{equation}
Projection measures here are one-dimensional Lebesgue measures.
\end{prop}

\subsection{The finite probability space and the pair integral}
We first sample independent uniform permutations at every potential grid square of depths $0,\ldots,m-1$. Here we ignore those permutations whose parent square is not retained. This finite product space gives the desired model. With this model, we see that each specified level-$r$ square survives with probability $4^{-r}$. The reason is that one specified child on its ancestry is selected at each independent generation with probability $1/4$. In view of the one-child-per-column and
one-child-per-row rules, we can prove~\eqref{rf:set} by induction.

Fix a realization and we use the notations $P=P_{m,\omega}$ and $n=n_{m,\omega}$ for convenience. It is clear that every strip has an $x$-section of length one, and $\int_R^{eR}dt/t=1$. The Fubini theorem yields~\eqref{rf:mass}.
For $i<j$ put $d=j-i$ and $h=P(i)-P(j)$. A simple calculation shows that the overlap length of the
two unit intervals at time $t$ is $(1-|dt-h|)_+$. On the other hand, the integral of $(1-|dt-h|)_+$ over
all real $t$ is $1/d$. Hence its integral with weight $1/t$ on $[R,eR]$ is at most $1/(Rd)$.

Now we are going to prove the pair estimate (\ref{rf:pairs}). Observe that only points $(t,x)$ which lie in at least two unit-width strips are relevant. Now we assign this pair of squares, related to the $i-th$ and $j-th$ strips, to its last common retained parent. If the parent's side length is $S/N$, where $S=4^r$ and $1\leq r\leq m$, its horizontal indices form an aligned block of $S$ integers and its row
indices lie in a block of $S$ integers. Hence $|h|\leq S-1$. In addition, positive overlap at $t\geq R$ requires $dt<h+1\leq S$, so $d<S/R$. The two horizontal indices are in different children of this parent. For a fixed difference $d$, they cross at least one of the three boundaries between its child-column blocks. At most $d$ pairs cross any one boundary, since the first index must be one of the $d$ preceding integers. Thus at most $3d$ assigned pairs have difference $d$, contributing at most $3/R$ in total. There are at most $S/R$ positive integers $d<S/R$, so this parent contributes at most $3S/R^2$. 

On the other hand, it is clear that there are $N/S$ retained parents of this side length and $m$ choices of side length. This proves~\eqref{rf:pairs}.

\subsection{A word family and its geometric consequence}
We first prove Proposition~\ref{rf:projection} for $4\leq s\leq4^k$.
Let $\Lambda=\{1,2,3,4\}^2$. For a word
$\eta=((a_1,b_1),\ldots,(a_r,b_r))$, let $Q(\eta)$ be the
level-$r$ square whose lower left corner is
\[
 \sum_{j=1}^r(a_j-1,b_j-1)4^{-j}.
\]
Put $\ell=k+2$ and $\alpha=(1,1)$. Let $\mathcal W$ be the
length-$\ell$ words whose first two symbols are $(1,1),(4,1)$ and
whose remaining $k$ symbols belong to $\{4\}\times\{1,2,3,4\}$.
Their closed squares fill the rectangle
\begin{equation}\label{rf:Dk}
 D_k=[1/4-4^{-k-2},1/4]\times[0,1/16].
\end{equation}
Only containment in this rectangle will be used.

A line of slope $s$ meeting $D_k$ has vertical coordinate $v_0$ at
horizontal coordinate $1/4$ satisfying
\[
 0\leq v_0\leq1/16+s4^{-k-2}\leq1/8.
\]
At horizontal coordinate $1/2$, its vertical coordinate is
$v_0+s/4\geq1$. In the second column $[1/4,1/2)$, its segment in
the bottom row has vertical length at least $1/4-v_0\geq1/8$,
and its segment in each other row has vertical length $1/4$.
Euclidean length is at least vertical length. Thus the line meets
each of the four squares of this second column in a segment of
length at least $1/8$.

Every permutation selects one second-column square, even when
conditioned on retaining $\alpha$ in the first column. Hence
the conditional expected length of the intersection with retained
first-generation children outside $Q(\alpha)$ is at least $1/8$.
By independent retention below those children, the expected length
in their depth-$d$ descendants, conditional on selecting $\alpha$,
is at least
\begin{equation}\label{rf:sibling-length}
 \tfrac18\,4^{-(d-1)}\qquad(d\geq1).
\end{equation}
This follows by integrating the survival probability $4^{-(d-1)}$
along the line segments. A line of nonzero finite slope meets the
grid boundaries at only finitely many points at each finite level;
these do not change the length calculation.

\subsection{The word probability}
In this subsection, let $\lambda_1,\ldots,\lambda_m$ be independent
uniform letters of the full alphabet $\Lambda$. They count
all terminal addresses uniformly and are not the random retained-tree
sampling. Set $q=m-k-1=m-\ell+1>0$. For $1\leq a\leq q$, let
$A_a$ be the event that the window starting at $a$ belongs to
$\mathcal W$. Since $\#\mathcal W=4^k$ and $\#\Lambda=16$,
\begin{equation}\label{rf:p}
 p=\mathbb{P}(A_a)=\frac{4^k}{16^{k+2}}=4^{-k-4}.
\end{equation}
Let $X=\sum_{a=1}^q\mathbf{1}_{A_a}$ and $\mu=\mathbb{E}(X)=qp$.

We need an intersection estimate for failures, which we prove directly.
The symbol $\alpha$ occurs only at the beginning of a word in
$\mathcal W$. Thus $A_a,A_b$ cannot both occur when
$a<b<a+\ell$. For $J\subset\{1,\ldots,b-1\}$, put
$J_{\mathrm{far}}=\{a\in J:a\leq b-\ell\}$. On $A_b$ all the
events with indices in $J\setminus J_{\mathrm{far}}$ fail
automatically. The letters determining $A_b$ are disjoint from
those determining the events indexed by $J_{\mathrm{far}}$, so
\begin{align}
 \mathbb{P}\left(A_b\cap\bigcap_{a\in J}A_a^c\right)
 &=p\mathbb{P}\left(\bigcap_{a\in J_{\mathrm{far}}}A_a^c\right)\notag\\
 &\geq p\mathbb{P}\left(\bigcap_{a\in J}A_a^c\right).
 \label{rf:failure-step}
\end{align}
Subtract this from $\mathbb{P}(\bigcap_{a\in J}A_a^c)$ and induct on
the number of indices to obtain
\begin{equation}\label{rf:failures}
 \mathbb{P}\left(\bigcap_{a\in I}A_a^c\right)\leq(1-p)^{\#I}
 \qquad(I\subset\{1,\ldots,q\}).
\end{equation}
For $h>0$, expand
\[
 e^{-hX}=\prod_{a=1}^q
       \bigl[e^{-h}+(1-e^{-h})\mathbf{1}_{A_a^c}\bigr].
\]
Since all the coefficients for products of $\mathbf{1}_{A_a^c}$ are nonnegative, we deduce from~\eqref{rf:failures} that
\[
 \mathbb{E} e^{-hX}\leq[1-p+pe^{-h}]^q
        \leq\exp[-\mu(1-e^{-h})].
\]
Markov's inequality with $h=\log2$ now yields
\begin{equation}\label{rf:tail}
 \mathbb{P}(X<\mu/2)
 \leq\exp\bigl(\mu(\log2/2-1/2)\bigr)
 \leq e^{-\mu/8},
\end{equation}
where $\log2<3/4$ was used.

Let $\mathcal G$ be the deterministic set of length-$m$ addresses
with $X\geq\mu/2$, and $\mathcal B$ its complement. Then
\begin{equation}\label{rf:bad-count}
 \frac{\#\mathcal B}{16^m}\leq e^{-\mu/8}.
\end{equation}
For $k\geq2$, induction gives $2(k+1)\leq4^k$. Since $m\geq4^k$,
$q\geq m/2$, and hence
\begin{equation}\label{rf:mu}
 \mu\geq\frac{m}{2\cdot4^{k+4}}.
\end{equation}
These are inequalities between real numbers; no integrality or lower
bound of one for $\mu/2$ is required.

\subsection{First good hit method}
Fix a scalar intercept $z$ and write $L_z=\pi_s^{-1}(z)$. Then $L_z=\{(t,x):x=st+\sqrt{1+t^2}z\}$ is a straight line with slop $s$. 
Now order $\Lambda$ in any way with $\alpha$ minimal and use the induced
lexicographic order on full words. On the event that $L_z$ hits a
retained $\mathcal G$ square, let $\lambda$ be the first such
address. Write $E_\lambda$ for this event. With this definition, the events $E_\lambda$
are disjoint and exhaust the good-hit event; condition only on those of positive probability.

Suppose a $\mathcal W$ occurrence in $\lambda$ starts at position
$r+1$, with $0\leq r\leq m-\ell$. Let $Q_r$ be its depth-$r$
ancestor and $Q_{r+1}$ the next child. In local coordinates the child
has symbol $\alpha$, and the normalized line meets the corresponding
$\mathcal W$ square, hence $D_k$.

The first-hit conditioning leaves precisely the sibling variables needed
for~\eqref{rf:sibling-length} unexposed. Indeed every sibling of
$Q_{r+1}$ in $Q_r$ has a symbol later than $\alpha$. A full address
earlier than $\lambda$ is therefore either outside $Q_r$ or inside
$Q_{r+1}$; it cannot be in another child of $Q_r$. Consequently
$E_\lambda$ is the intersection of (i) the event that the permutation
at $Q_r$ selects $\alpha$, and (ii) an event $D_\lambda$ determined
by variables other than that permutation and the descendant variables
in all sibling subtrees $Q_r\setminus Q_{r+1}$. The latter event
includes retention of $Q_r$, the ancestor restrictions, and the survival
and earlier-address conditions inside $Q_{r+1}$ and outside $Q_r$.
It uses no descendant variables of the other children.

By the finite product structure, conditional on $E_\lambda$ the
permutation at $Q_r$ has its original law conditional on selecting
$\alpha$, and all other-child descendant permutations retain their
original independent laws. This does not assert independence among
the children selected by one permutation.

Set $Y=4^m\operatorname{length}(L_z\cap S_m)$. Applying
\eqref{rf:sibling-length} with $d=m-r$ and rescaling line length by
$4^{-r}$ yields
\begin{align}
 &\mathbb{E}\left[4^m\operatorname{length}
  \bigl(L_z\cap S_m\cap(Q_r\setminus Q_{r+1})\bigr)
                         \,\middle|\,E_\lambda\right]\notag\\
 &\hspace{35mm}\geq4^m4^{-r}\tfrac18\,4^{-(m-r-1)}=\tfrac12.
 \label{rf:conditional-piece}
\end{align}
Along one address the sets $Q_r\setminus Q_{r+1}$ are pairwise
disjoint. Summing over its occurrences gives
\begin{equation}\label{rf:conditional-total}
 \mathbb{E}[Y\mid E_\lambda]\geq X(\lambda)/2\geq\mu/4.
\end{equation}
Unconditionally, each point in the unit square survives with
probability $4^{-m}$. Fubini along the line gives
\[
 \mathbb{E} Y=\operatorname{length}(L_z\cap[0,1)^2)\leq\sqrt2.
\]
Averaging~\eqref{rf:conditional-total} over $E_\lambda$ proves
\begin{equation}\label{rf:good-hit}
 \mathbb{P}[L_z\hbox{ hits a retained }\mathcal G\hbox{ square}]
       \leq4\sqrt2/\mu.
\end{equation}
All possible intercepts lie in the projection of the unit square,
whose length is at most $\sqrt2$. Thus the expected projection
length of retained good squares is at most $8/\mu$.

For the bad squares, the union bound, their survival probability,
and~\eqref{rf:bad-count} give
\begin{align}
 \int_\bR\mathbb{P}[L_z\hbox{ hits a retained }\mathcal B\hbox{ square}]\,dz
 &\leq4^{-m}\sum_{\eta\in\mathcal B}|\pi_sQ(\eta)|\notag\\
 &\leq\sqrt2\,4^{-2m}\#\mathcal B
 \leq\sqrt2 e^{-\mu/8}.
 \label{rf:bad-hit}
\end{align}
Combining the two parts, using $e^{-v}\leq1/v$ for $v>0$, gives
\begin{align}
 \mathbb{E}|\pi_s S_m|
 &\leq8/\mu+\sqrt2 e^{-\mu/8}
 \leq(8+8\sqrt2)/\mu<20/\mu\notag\\
 &\leq10240\,4^k/m<2^{14}4^k/m.
 \label{rf:projection-finished}
\end{align}

To retain an exceptional-set version as well, define
\[
 E_{s,k,m}=\left\{z:
 \mathbb{P}[L_z\hbox{ hits a retained }\mathcal B\hbox{ square}]
                  >e^{-\mu/16}\right\}.
\]
The set is measurable since all the constructions are finite.
Equation~\eqref{rf:bad-hit} implies
\[
 |E_{s,k,m}|\leq\sqrt2 e^{-\mu/16}
 \leq\sqrt2\exp\left(-\frac{m}{8192\cdot4^k}\right).
\]
Outside it the total hit probability is at most
\[
 4\sqrt2/\mu+e^{-\mu/16}<22/\mu
       \leq11264\,4^k/m<2^{14}4^k/m.
\]
This proves the positive-slope assertions of
Proposition~\ref{rf:projection}.

Now consider the negative slop case $s<0$. Note that reflection $(u,v)\mapsto(u,1-v)$ preserves the law: it permutes the
row labels at every parent and sends independent uniform permutations to independent uniform permutations. It takes slope $s$ to $-s$. Moreover, the scalar projection coordinate changes by an isometry and a translation. For these reasons, the estimates therefore also hold for negative slopes. Changing square-edge
conventions can affect whether a nonzero finite-slope line hits a square only at an intercept through a grid vertex: at a nonvertex edge point the line enters the interior on one side. At fixed depth there are only finitely many such intercepts. We can add them to the exceptional set with measure unchanged. Expected projection lengths and the positive-length segments used earlier are unchanged as well. This completes the proof of Proposition~\ref{rf:projection}.

\subsection{From whole-square projections to the actual thin strips}
Fix $R\geq2000$ and $m\geq4eR$, and let
$k=\lceil\log_4(eR)\rceil$. Then $k\geq2$,
$eR\leq4^k<4eR$, and $m\geq4^k$. For $t\in[R,eR]$ set
\begin{equation}\label{rf:projection-coordinate}
 z=\frac{x+t/2}{N\sqrt{1+t^2}}.
\end{equation}
In (\ref{rf:set}), the center of $i-$th square is
$c_i=((i+1/2)/N,(P_{m,\omega}(i)+1/2)/N)$, with projection
\[
 \pi_{-t}(c_i)=
 \frac{it+t/2+P_{m,\omega}(i)+1/2}{N\sqrt{1+t^2}}.
\]
In (\ref{rf:multiplicity}), if $i-$th strip contains $(t,x)$, then the difference between
this number and~\eqref{rf:projection-coordinate} has absolute value
less than $1/(2N\sqrt{1+t^2})$. The open vertical segment of length
$1/N$ through $c_i$ lies in its retained square and projects onto
exactly that open interval. Therefore
\begin{equation}\label{rf:thin-inclusion}
 \{x:n_{m,\omega}(t,x)>0\}
 \subset\left\{x:\frac{x+t/2}{N\sqrt{1+t^2}}
                           \in\pi_{-t}(S_m(\omega))\right\}.
\end{equation}
This is an inclusion for the actual unit-width strips. Neither their
multiplicities nor their pair integrals have been replaced by counts
of whole squares; $t/2$ is one common output translation for every index. In the equation (\ref{rf:projection-coordinate}) for $z$, we see that the derivative in $x$ of the projection coordinate is
$1/(N\sqrt{1+t^2})$. It follows immediately from Proposition~\ref{rf:projection} that
\begin{align}
 \mathbb{E}|\{x:n_{m,\omega}(t,x)>0\}|
 &\leq N\sqrt{1+t^2}\,\frac{2^{14}4^k}{m}\notag\\
 &\leq8e^2\,2^{14}\frac{NR^2}{m}
 \leq2^{21}\frac{NR^2}{m}.
 \label{rf:thin-final}
\end{align}
Here $\sqrt{1+t^2}\leq2t\leq2eR$, $4^k<4eR$, and
$8e^2<72<128$. Integrate with respect to $dt/t$ over $[R,eR]$,
which has total mass one, to obtain~\eqref{rf:thin-support}.
The finite law and the list $P_{m,\omega}$ are the same for every
$t$ and $R$. Together with the pair calculation above, this completes the proof of Theorem~\ref{rf:estimates}.

\section{Construction of the smooth counterexamples}
\label{sec:counterexample}
In this section, we shall prove Theorem~\ref{thm:main}. The estimates used are Theorem~\ref{rf:estimates} for the same recursive permutation law and
the finite-window embedding of Lemma~\ref{tr:window}. We include the final coordinate changes explicitly to track various constants.

\subsection{One depth and two common thresholds}
Fix $J\geq1$. Define
\begin{equation}\label{ce:parameters}
 R_j=2000e^j\quad(0\leq j<J),\qquad R_*=R_{J-1},\qquad
 T_{\mathrm{end}}=2000e^J,\qquad
 m=\lceil R_*^2\rceil,\qquad N=4^m.
\end{equation}
Let $P_\omega=P_{m,\omega}$ be the random permutation of
Theorem~\ref{rf:estimates}, and set
\[
 b_i=P_\omega(i)+\tfrac12,\qquad
 n_\omega(t,x)=\sum_{i=0}^{N-1}
       \mathbf{1}_{\{|x-it-b_i|<1/2\}},\qquad
 W_j=[R_j,eR_j]\times\R.
\]
All bands use this one finite probability space and this one depth. Put
\begin{equation}\label{ce:thresholds}
 \begin{gathered}
 C_s=2^{21},\qquad L=\frac{m}{4C_s}=\frac{m}{2^{23}},\qquad
 C_*=2^{31},\\
 U=C_*L=256m,\qquad Y_\omega(t,x)=t^2n_\omega(t,x).
 \end{gathered}
\end{equation}
These thresholds are independent of $j$ and $\omega$. Since $R_*\geq2000>4e$,
we have $m\geq R_j^2$ and $m\geq4eR_j$ for every $j$. Theorem~\ref{rf:estimates}
therefore gives
\begin{align}
 \int_{W_j}n_\omega\,\frac{dt\,dx}{t}&=N,\label{ce:mass}\\
 \int_{W_j}n_\omega^2\,\frac{dt\,dx}{t}
     &\leq N\left(1+\frac{6m}{R_j^2}\right),\label{ce:pair}\\
 \mathbb{E}\int_{W_j}\mathbf{1}_{\{n_\omega>0\}}\,\frac{dt\,dx}{t}
     &\leq\frac{C_sNR_j^2}{m}.
     \label{ce:support}
\end{align}
As pointed out in $\S$3, the first two estimates hold for each realization; the last one is an expectation for that same law.

\subsection{Capturing middle mass with one realization}
On $\{Y_\omega\leq L\}\cap\{n_\omega>0\}$,
$n_\omega\leq L/t^2\leq L/R_j^2$. Hence
\begin{align}
 \mathbb{E}\int_{W_j}n_\omega\mathbf{1}_{\{Y_\omega\leq L\}}
                    \,\frac{dt\,dx}{t}
 &\leq\frac{L}{R_j^2}
       \mathbb{E}\int_{W_j}\mathbf{1}_{\{n_\omega>0\}}\,\frac{dt\,dx}{t}
 \leq\frac{C_sNL}{m}=\frac N4.
 \label{ce:low-tail}
\end{align}
Clearly, points where $n_\omega=0$ contribute zero. On $\{Y_\omega>U\}$,
$n_\omega<(t^2/U)n_\omega^2$. For every realization,
\begin{align}
 \int_{W_j}n_\omega\mathbf{1}_{\{Y_\omega>U\}}\,\frac{dt\,dx}{t}
 &\leq\frac{e^2R_j^2}{U}
             \int_{W_j}n_\omega^2\,\frac{dt\,dx}{t}\notag\nonumber\\
 &\leq\frac{e^2N(R_j^2+6m)}{256m}\nonumber\\
 &\leq\frac{7e^2N}{256}<\frac N4.
 \label{ce:high-tail}
\end{align}
The last strict inequality follows from $e<3$ and $63<64$.
The three regions $Y\leq L$, $L<Y\leq U$, and $Y>U$ partition each
band. Subtracting~\eqref{ce:low-tail} and~\eqref{ce:high-tail}
from~\eqref{ce:mass}, and then summing expectations, we obtain
\begin{equation}\label{ce:expected-middle}
 \mathbb{E}\sum_{j=0}^{J-1}\int_{W_j}
        n_\omega\mathbf{1}_{\{L<Y_\omega\leq U\}}\,\frac{dt\,dx}{t}
       \geq\frac{JN}{2}.
\end{equation}
This sum takes values between zero and $JN$ on a finite probability
space. By the definition of expectation, one can see that there is one realization $\omega_J$ for which the above sum is
at least $JN/2$. Fix this realization throughout the rest of this paper. For convenience, we shall suppress $\omega$
in $P,b_i,n,Y$. No independence between the bands is asserted or needed, and no separate realization or threshold is chosen for any band.

\subsection{From captured mass to weighted area}
Let
\begin{equation}\label{ce:A}
 A=\left(\bigcup_{j=0}^{J-1}W_j\right)\cap\{L<t^2n(t,x)\leq U\}.
\end{equation}
These strip $W_j$ overlap only at finitely many $t$. Hence
\begin{equation}\label{ce:captured-mass}
 \int_A n(t,x)\,\frac{dt\,dx}{t}\geq\frac{JN}{2}.
\end{equation}
On $A$ there is an active strip, $0\leq i<N$, and
$1/2\leq b_i\leq N-1/2$. For $t\leq T_{\mathrm{end}}$, this implies
$0<x<N(T_{\mathrm{end}}+1)$. Thus $A$ is contained in
\[
 K_0=[2000,T_{\mathrm{end}}]\times[-1,N(T_{\mathrm{end}}+2)].
\]
On this compact rectangle define the finite measure
\begin{equation}\label{ce:nu}
 d\nu=t^{-3}\,dt\,dx.
\end{equation}
Since $Y=t^2n\leq U=C_*L$ on $A$,
\[
 \int_A n\,\frac{dt\,dx}{t}=\int_A Y\,d\nu\leq C_*L\nu(A).
\]
Consequently
\begin{equation}\label{ce:area-lower}
 L\nu(A)\geq\frac{JN}{2C_*}>0.
\end{equation}

\subsection{One thin source for the full set}
For $0<\epsilon<1/4$ let
\begin{equation}\label{ce:thin-source}
 E_\epsilon=\bigcup_{i=0}^{N-1}
    (-i-\epsilon/2,-i+\epsilon/2)
                  \times(b_i-1/2,b_i+1/2),\qquad
 h_\epsilon=\mathbf{1}_{E_\epsilon}.
\end{equation}
The horizontal intervals are disjoint, so
\begin{equation}\label{ce:thin-mass}
 \norm{h_\epsilon}_1=N\epsilon.
\end{equation}
The substitution $u=-i+v$ in~\eqref{tr:T} gives
\begin{equation}\label{ce:thin-limit}
 \frac{Th_\epsilon(t,x)}{\epsilon}
 =\frac1t\sum_{i=0}^{N-1}\frac1\epsilon
       \int_{-\epsilon/2}^{\epsilon/2}
          \mathbf{1}_{\{|x-it+tv-b_i|<1/2\}}\,dv.
\end{equation}
Off the lines $x=it+b_i\pm1/2$, each average converges
to its strip indicator. Thus
\begin{equation}\label{ce:Gepsilon}
 G_\epsilon(t,x):=\frac{t^3Th_\epsilon(t,x)}{\epsilon}
      \longrightarrow t^2n(t,x)=Y(t,x)
\end{equation}
almost everywhere on $K_0$, and hence $\nu$-almost everywhere on $A$.
Because $Y>L$ on $A$, dominated convergence for the relevant indicators
and the finiteness of $\nu(A)$ allow a single $\epsilon\in(0,1/4)$ such that
\begin{equation}\label{ce:epsilon-choice}
 \nu\bigl(A\cap\{G_\epsilon>3L/4\}\bigr)\geq\tfrac34\nu(A).
\end{equation}
This choice is made after the whole set $A$ has been fixed. In particular
the same thinness parameter applies to every band. Fix this $\epsilon$
and abbreviate $h=h_\epsilon$.

\subsection{One smoothing with exact mass}
Choose a nonnegative $\rho\in C_c^\infty(\bR^2)$ with integral one,
and set $\rho_\delta(w)=\delta^{-2}\rho(w/\delta)$ and
$F_\delta=h*\rho_\delta$. These functions are nonnegative, smooth
and compactly supported. Moreover, we have
\begin{equation}\label{ce:smooth-mass}
 \norm{F_\delta}_1=\norm h_1=N\epsilon.
\end{equation}
Also $\norm{F_\delta-h}_1\to0$. For clarity, for this input no
pointwise differentiation theorem is required: the symmetric difference
of a bounded rectangle with a small translate has area tending to zero;
for a finite union it is bounded by the sum of the corresponding rectangle
differences. Hence $\norm{h(\cdot-w)-h}_1\to0$ as $w\to0$, and
averaging against $\rho_\delta$ proves the assertion.

By~\eqref{tr:section-L1},
\begin{align}
 \int_{2000}^{T_{\mathrm{end}}}\int_{\bR}
       |T(F_\delta-h)(t,x)|\,dx\,dt
 &\leq\log(T_{\mathrm{end}}/2000)\norm{F_\delta-h}_1\notag\\
 &=J\norm{F_\delta-h}_1.
 \label{ce:smooth-error}
\end{align}
Let $G_\delta=t^3TF_\delta/\epsilon$. The density in~\eqref{ce:nu}
cancels the factor $t^3$, and therefore
\[
 \int_A|G_\delta-G_\epsilon|\,d\nu
       \leq\frac J\epsilon\norm{F_\delta-h}_1.
\]
Choose one $\delta>0$ for which this is less than $L\nu(A)/16$.
The subset where $|G_\delta-G_\epsilon|\geq L/4$ then has
$\nu$-measure less than $\nu(A)/4$. Together
with~\eqref{ce:epsilon-choice}, this yields
\begin{equation}\label{ce:strict-level}
 \nu\bigl(A\cap\{G_\delta>L/2\}\bigr)\geq\tfrac12\nu(A).
\end{equation}
Indeed on the retained set $G_\epsilon>3L/4$ and the error is
strictly less than $L/4$. No assumption on the measure of a level-set
boundary is needed. Fix $F=F_\delta$ with this one smoothing parameter.

\subsection{Swapping the coordinates}
Define $G(u,v)=F(v,u)$. Then $G\in C_0^\infty(\bR^2)$ is nonnegative
and $\norm G_1=N\epsilon$. The output change
\begin{equation}\label{ce:inversion}
 s=1/t,\qquad z=-x/t
\end{equation}
is a diffeomorphism of the positive half-plane. Directly from the
definition of $T$, with $u=x+tv$, we have
\begin{align}
 TG(1/t,-x/t)
 &=t\int_{\mathbb{R}} F((u-x)/t,u)\,du\notag\\
 &=t^2\int_{\mathbb{R}} F(v,x+tv)\,dv=t^3TF(t,x).
 \label{ce:swap}
\end{align}
The Jacobian matrix of~\eqref{ce:inversion} has rows
$(-t^{-2},0)$ and $(x/t^2,-t^{-1})$. Its absolute determinant is
$t^{-3}$; thus $ds\,dz=d\nu$.

Let $K'$ be the image of $K_0$. It is compact and its first coordinate
lies in $[1/T_{\mathrm{end}},1/2000]$, bounded away from zero. Put
\[
 \lambda=\epsilon L/2>0,\qquad
 B=\{(s,z)\in K':TG(s,z)>\lambda\}.
\]
The image of the set in~\eqref{ce:strict-level} is contained in $B$,
so $|B|\geq\nu(A)/2$. Using~\eqref{ce:area-lower} gives
\begin{equation}\label{ce:T-ratio}
 \frac{\lambda|B|}{\norm G_1}
 \geq\frac{(\epsilon L/2)(\nu(A)/2)}{N\epsilon}
 =\frac{L\nu(A)}{4N}
 \geq\frac{J}{8C_*}=\frac{J}{2^{34}}.
\end{equation}

\subsection{Embedding the same smooth source into the original operator}
We apply Lemma~\ref{tr:window} to $G,K',\lambda$; the following details
also make explicit that the ratio in~\eqref{ce:T-ratio} is preserved.
Choose $U_0,W_0\geq1$ with
$\supp G\subset[-U_0,U_0]\times[-W_0,W_0]$. Fix $b>0$ with
$bW_0<1/16$, and take $a>0$ sufficiently small that $aU_0<1/16$.
Set
\begin{equation}\label{ce:final-source}
 G_a(u',w')=\frac1{ab}G\left(\frac{u'-1/2}{a},
                                  \frac{w'-3/4}{b}\right),
 \qquad f_J(u',v')=G_a(u',v'+(u')^2).
\end{equation}
The source changes give
\begin{equation}\label{ce:final-mass}
 \norm{f_J}_1=\norm{G_a}_1=\norm G_1=N\epsilon>0.
\end{equation}
The support of $G_a$ lies in
$(7/16,9/16)\times(11/16,13/16)$, so $0<w'-(u')^2<1$ with
positive margins. Thus $f_J\geq0$ belongs to $C_c^\infty((0,1)^2)$.

For $(s,z)\in K'$, set
\begin{equation}\label{ce:final-output}
 s'=\frac ba s,\qquad z'=bz+\tfrac34-\tfrac{s'}2,
 \qquad x'=s'/2,\qquad y'=z'+(s')^2/4.
\end{equation}
The covariance and the total output Jacobian are
\begin{equation}\label{ce:final-covariance}
 TG_a(s',z')=\frac a{b^2}TG(s,z),\qquad
 \left|\frac{\partial(x',y')}{\partial(s,z)}\right|=\frac{b^2}{2a}.
\end{equation}
The first identity follows by substituting $u'=1/2+au$; the Jacobian
is the product $b^2/a$ and $1/2$ for the two changes in
\eqref{ce:final-output}. Since $K'$ is compact with $s$ bounded below
by a positive number, decreasing the single $a$ further makes
$x'>2$ and $y'>5$ uniformly on its image: $s'$ tends uniformly to
infinity and
\[
 y'=(s')^2/4-s'/2+3/4+bz.
\]
All support conclusions in~\eqref{ce:final-source} persist.

The substitution $u'=x'-\sqrt{y'-v'}$ yields, at such outputs,
\[
 Pf_J(x',y')=\int_{\mathbb{R}}
       \frac{G_a(u',y'-(x')^2+2x'u')}{x'-u'}\,du'.
\]
Every nonzero integrand has $0<u'<1$ and
$y'-(x'-u')^2\in(0,1)$. Since $x'>2$, the latter condition forces
$x'-u'>2$, so the substitution covers the entire integrand's support.
Also $(x'-u')^{-1}\geq(x')^{-1}$ and $s'=2x'$, whence
\begin{equation}\label{ce:P-lower}
 Pf_J(x',y')\geq2TG_a(s',z').
\end{equation}
Let $V_J$ be the image of $B$ under~\eqref{ce:final-output} and set
$\theta_J=2a\lambda/b^2$. It is a bounded measurable set in
$\{x'>2,y'>5\}$, and~\eqref{ce:final-covariance}--\eqref{ce:P-lower}
give $Pf_J>\theta_J$ on it.

For $t<0$, a nonzero value $f_J(x'-t,y'-t^2)$ would require a horizontal
source coordinate $x'-t>x'>2$, contrary to the support in $0<u'<1$.
The entire negative branch therefore vanishes. A nonzero positive term
requires $y'-t^2\in(0,1)$, hence $t>\sqrt{y'-1}>2$, and $t$ is
also bounded at each fixed output. The original integral is absolutely
convergent there. Substitution in the positive branch gives
$Hf_J=Pf_J>\theta_J$ on $V_J$. Finally the threshold and area factors
cancel exactly:
\begin{equation}\label{ce:final-ratio}
 \frac{\theta_J|V_J|}{\norm{f_J}_1}
 =\frac{(2a\lambda/b^2)(b^2/(2a))|B|}{\norm G_1}
 =\frac{\lambda|B|}{\norm G_1}\geq\frac{J}{2^{34}}.
\end{equation}

\subsection{The conlusion}
The zero extension of each $f_J$ is Schwartz, since its support is compact
in the open unit square. At the positive threshold $\theta_J$,
$\{|Hf_J|>\theta_J\}$ contains $V_J$. If~\eqref{eq:weak-question}
held for a finite $C$, equation~\eqref{ce:final-ratio} would imply
$C\geq J/2^{34}$ for every integer $J\geq1$, a contradiction.
This proves Theorem~\ref{thm:main}.\hfill$\square$\\
\\

\noindent{\bf Acknowledgements.} During the preparation of this work, the authors used AI tools to suggest possible research directions, to assist in checking the correctness of some arguments, and to proofread the manuscript for language and spelling. The authors take full responsibility for the content of this article.

\end{document}